\documentclass[11pt]{article}
\usepackage[T1]{fontenc}
\usepackage[utf8]{inputenc}
\usepackage{lmodern}
\usepackage{amsmath,amssymb,amsthm}
\usepackage[margin=1in]{geometry}
\usepackage{microtype}
\usepackage[colorlinks=true,linkcolor=blue,citecolor=blue,urlcolor=blue]{hyperref}
\AtBeginDocument{%
  \setlength{\abovedisplayskip}{5pt plus 1pt minus 1pt}%
  \setlength{\belowdisplayskip}{5pt plus 1pt minus 1pt}%
  \setlength{\abovedisplayshortskip}{0pt plus 1pt}%
  \setlength{\belowdisplayshortskip}{3pt plus 1pt minus 1pt}%
}
\makeatletter
\renewcommand{\@maketitle}{%
  \newpage\null\vskip 0.25em
  \begin{center}%
    \let\footnote\thanks
    {\LARGE\@title\par}%
    \vskip 0.5em
    {\large\lineskip 0.5em
      \begin{tabular}[t]{c}\@author\end{tabular}\par}%
  \end{center}%
  \par\vskip 0.3em
}
\renewcommand\section{\@startsection{section}{1}{\z@}%
  {-2.2ex \@plus -0.5ex \@minus -0.2ex}%
  {0.9ex \@plus 0.2ex}%
  {\normalfont\Large\bfseries}}
\renewcommand\paragraph{\@startsection{paragraph}{4}{\z@}%
  {1.5ex \@plus 0.5ex \@minus 0.2ex}%
  {-1em}%
  {\normalfont\normalsize\bfseries}}
\renewenvironment{proof}[1][\proofname]{%
  \par\pushQED{\qed}\normalfont
  \topsep3\p@\@plus1\p@\relax
  \trivlist
  \item[\hskip\labelsep\itshape #1\@addpunct{.}]\ignorespaces
}{%
  \popQED\endtrivlist\@endpefalse
}
\makeatother
\newtheoremstyle{compactplain}
  {4pt plus 1pt minus 1pt}{4pt plus 1pt minus 1pt}
  {\itshape}{}{\bfseries}{.}{0.5em}{}
\theoremstyle{compactplain}
\newtheorem{theorem}{Theorem}
\newtheorem{proposition}{Proposition}
\newtheorem{lemma}{Lemma}
\newtheorem{corollary}{Corollary}
\theoremstyle{remark}

\newcommand{\C}{\mathbb C}
\newcommand{\Z}{\mathbb Z}
\newcommand{\SL}{\mathrm{SL}_2(\C)}
\newcommand{\Sing}{\operatorname{Sing}}
\newcommand{\Reg}{\operatorname{Reg}}
\newcommand{\Hom}{\operatorname{Hom}}
\title{\parbox{\textwidth}{\centering
The Regular Loci of \(\mathrm{SL}(2,\mathbb C)\)\\[0.2em]
Representation Varieties of Torus Knot Groups\par}}
\author{S.~Liriano}
\date{}
\hypersetup{
  pdftitle={The Regular Loci of SL(2,C) Representation Varieties of Torus Knot Groups},
  pdfauthor={S. Liriano}
}

\begin{document}
\maketitle

\begin{abstract}
\setlength{\emergencystretch}{1em}
For relatively prime integers \(p,q>1\), put
\(G_{q,p}=\langle x,y\mid x^p=y^q\rangle\),
\(R=\Hom(G_{q,p},\SL)\), and \(g=(p-1)(q-1)/2\).
We compute the integral singular homology of
\(\Reg R\). The full variety is path connected, its singular locus
has \(2g\) connected components, and its regular locus has \(g+1\)
connected components. The nonzero positive-degree homology groups
of the regular locus are
\(H_1\cong H_2\cong H_5\cong\Z^{2g}\) and
\(H_3\cong\Z^{3g+1}\oplus(\Z/2\Z)^g\).
The order-two torsion arises from the self-intersection number
\(\pm2\) of a compact two-sphere in a smooth affine quadric.
We then apply the
central-fiber homology theorem for cyclically pinched presentations
to obtain \(H_4(R;\Z)\cong\Z^g\). The regular locus has
vanishing fourth homology, and \(H_k(R;\Z)=0\) for \(k>4\).
\end{abstract}

\section{Introduction and the regular-locus formula}

Let \(w\) be a nontrivial freely reduced word in the free group
\(F_r=\langle x_1,\ldots,x_r\rangle\) of rank \(r\ge1\), and let
\(A\) be an affine algebraic group over an algebraically closed
field \(\Bbbk\), with identity \(1_A\). Substitution defines the
\emph{word map}
\[
E_w:A^r\longrightarrow A,\qquad
(a_1,\ldots,a_r)\longmapsto w(a_1,\ldots,a_r).
\]
This map is regular since multiplication and inversion in \(A\)
are regular. A choice of images for the generators determines a
homomorphism from \(F_r\) to \(A\). It factors through the
one-relator group \(G_w=\langle x_1,\ldots,x_r\mid w=1\rangle\)
precisely when the chosen tuple lies in the fiber over \(1_A\).
Thus the representation variety of \(G_w\) is
\[
R_A(G_w)=\Hom(G_w,A)=E_w^{-1}(1_A),
\]
where we give the fiber its reduced structure and the Zariski
topology.

In this note we take \(\Bbbk=\C\) and \(A=\SL\), and study the
set of regular points of the representation varieties of torus
knot groups. For relatively prime integers \(p,q>1\), put
\[
G_{q,p}=\langle x,y\mid x^p=y^q\rangle,\qquad
R=R_A(G_{q,p})=\Hom(G_{q,p},A).
\]
The relator is \(w=x^py^{-q}\), so evaluation on the two generators
identifies \(R\) with
\[
\{(X,Y)\in A^2:X^p=Y^q\}.
\]
We denote its regular locus by
\[
U=\Reg R=R\setminus\Sing R.
\]
All statements about connectedness, homotopy, and homology refer
to the Euclidean topology on complex points. Irreducible components
are understood in the algebraic sense. Dimensions are complex
unless explicitly stated to be real. We use ordinary singular
homology with integral coefficients and write
\(H_k(X)=H_k(X;\Z)\); \(\simeq\) denotes homotopy equivalence. Set
\[
g=\frac{(p-1)(q-1)}2,\qquad \mu=(p-1)(q-1)=2g.
\]
The integer \(g\) is the genus of the corresponding torus knot.

The regular locus is intrinsic to the representation variety:
an algebraic isomorphism of varieties restricts to an isomorphism
of their regular loci. For fixed \(A\), the algebraic isomorphism
type of \(\Reg R_A(G)\), and therefore its homotopy type and
integral homology, are invariants of the finitely generated group
\(G\).\footnote{Group isomorphisms induce algebraic isomorphisms of
representation varieties; see \cite[Section 1]{LirianoCP}.}

The character varieties of torus knot groups have been described
by Mu\~noz and Mart\'in-Morales--Oller-Marc\'en.\footnote{See
\cite{Munoz,MMOMCharacters}; for the numbers and dimensions of
representation-variety components, see \cite{MMOMRepresentations}.}
The present note computes the integral homology of the regular
locus of the representation variety before taking a quotient by
conjugation.

The component geometry of \(R\) and its singular locus are known:
\(R\) has one component isomorphic to \(A\) and \(g\) components
isomorphic to the product of two smooth affine quadric surfaces.
Their intersections are \(2g\) disjoint quadric surfaces.\footnote{See
\cite[Lemmas 1--2 and Proposition 3]{LirianoSing}. The present note uses
these results to compute the homology of their complement.}
The homology of the complement depends on these embeddings.
In the four-dimensional components, the relevant intersection
homomorphism has image generated by a vector with entries \(2\)
and \(-2\); its cokernel contains the torsion in the following formula.

\begin{theorem}\label{thm:regular}
The regular locus \(U\) has \(g+1\) connected components. For
every integer \(k\ge0\),
\[
H_k(U;\Z)\cong
\begin{cases}
\Z^{g+1}, & k=0,\\
\Z^{2g}, & k=1,2,5,\\
\Z^{3g+1}\oplus(\Z/2\Z)^g, & k=3,\\
0, & k=4\text{ or }k>5.
\end{cases}
\]
\end{theorem}

We prove this by applying the homological Thom isomorphism and the
long exact sequence of a pair to the individual components.
Section~\ref{sec:central} then applies the cyclically pinched
central-fiber theorem to the full variety, giving \(H_4(R)\cong\Z^g\).

\section{Components and the complement sequence}

Let
\[
Q=\{V\in\mathfrak{sl}_2(\C):V^2=I\}.
\]
Writing \(V=\left(\begin{smallmatrix}a&b\\c&-a\end{smallmatrix}\right)\)
identifies \(Q\) with \(a^2+bc=1\). After a complex linear change
of coordinates,\footnote{\(z_1=a,\;z_2=\tfrac{b+c}{2},\;z_3=\tfrac{b-c}{2i};\quad a=z_1,\;b=z_2+iz_3,\;c=z_2-iz_3\).} this becomes
\[
Q=\{z\in\C^3:z_1^2+z_2^2+z_3^2=1\}.
\]
We use this coordinate identification below.
For \(z=x+iy\), the equations are
\(|x|^2-|y|^2=1\) and \(x\cdot y=0\). Consequently,
\begin{equation}\label{eq:quadric-tangent}
TS^2\longrightarrow Q,\qquad
(u,v)\longmapsto\sqrt{1+|v|^2}\,u+iv
\end{equation}
is a diffeomorphism. In particular, the real sphere
\(L=Q\cap\mathbb R^3\) is a deformation retract, so \(Q\simeq S^2\).
Polar decomposition also gives \(A\simeq\mathrm{SU}(2)\cong S^3\).

Write the irreducible components of \(R\) as
\[
R=R_0\cup R_1\cup\cdots\cup R_g,
\qquad R_0\cong A,\quad R_j\cong Q\times Q\quad(1\le j\le g).
\]
The component \(R_0\) consists of commuting pairs. The isomorphism
\(\psi:A\longrightarrow R_0\) is given by
\(C\mapsto(C^q,C^p)\), with inverse
\((X,Y)\mapsto X^{\ell_1}Y^{\ell_2}\) for integers \(\ell_1,\ell_2\)
satisfying \(\ell_1q+\ell_2p=1\). The other components are products of noncentral
semisimple conjugacy classes with fixed traces and matching central
powers.\footnote{For \(\lambda\in\C^\times\setminus\{1,-1\}\),
the affine map \(V\longmapsto
\tfrac{\lambda+\lambda^{-1}}2 I+
\tfrac{\lambda-\lambda^{-1}}2 V\)
identifies \(Q\) with the conjugacy class of trace
\(\lambda+\lambda^{-1}\). The two factors in a component
correspond to eigenvalues \(\lambda,\eta\ne0,\pm1\) with
\(\lambda^p=\eta^q=\varepsilon\in\{1,-1\}\). Every pair in
their product therefore satisfies \(X^p=Y^q=\varepsilon I\).}
Distinct \(R_j\), \(1\le j\le g\), are disjoint. Using these
affine identifications, choose isomorphisms
\(\phi_j:R_j\longrightarrow Q\times Q\). Then
\begin{equation}\label{eq:intersections}
\phi_j(R_0\cap R_j)=\Delta_+\sqcup\Delta_-,\qquad
\Delta_\pm=\{(V,\pm V):V\in Q\}.
\end{equation}
Indeed, two \(2\times2\) complex matrices of trace zero whose
squares equal \(I\) commute precisely when the second equals
the first or its negative. Since every irreducible component of
\(R\) is smooth, a point on only one component is regular.
Conversely, a point on two components has at least two minimal
primes in its local ring, so that ring is not a domain and hence
is not regular.\footnote{A regular local ring is a domain; see
\cite[Tag 00NP]{Stacks}.}
Thus \(\Sing R\) consists exactly of these intersections.

Define \(U_0=R_0\setminus\Sing R\) and
\(W_j=R_j\setminus\Sing R\) for \(1\le j\le g\), and put
\(D=\psi^{-1}(\Sing R)\subset A\).
It follows that there is a topological disjoint union
\begin{equation}\label{eq:regular-decomposition}
U=U_0\sqcup\bigsqcup_{j=1}^{g}W_j,
\qquad
U_0\cong A\setminus D,\qquad
W_j\cong W:=(Q\times Q)\setminus(\Delta_+\cup\Delta_-).
\end{equation}
Here \(D\) is a disjoint union of \(\mu\) closed smooth
surfaces, each isomorphic to \(Q\). Each piece in
\eqref{eq:regular-decomposition} is open and closed in \(U\).
The embeddings have real codimension two for \(D\subset A\),
and real codimension four for \(\Delta_\pm\subset Q\times Q\).

\begin{lemma}\label{lem:thom}
Let \(D\) be a closed embedded submanifold of a smooth manifold
\(X\), of real codimension \(c\), with oriented normal bundle.
Put \(X^\circ=X\setminus D\). Then
\[
H_k(X,X^\circ;\Z)\cong H_{k-c}(D;\Z),
\]
where homology in negative degrees is zero. The long exact
sequence of the pair becomes
\begin{equation}\label{eq:complement-sequence}
\cdots\longrightarrow H_k(X^\circ)\longrightarrow H_k(X)
\longrightarrow H_{k-c}(D)
\longrightarrow H_{k-1}(X^\circ)\longrightarrow\cdots.
\end{equation}
The assertion applies to a finite disjoint union of submanifolds
of the same codimension.
\end{lemma}

\begin{proof}
Excision identifies the relative groups with those of a tubular
neighborhood and its complement of the zero section. Apply the
homological Thom isomorphism to the normal bundle, and then the
long exact sequence of the pair.\footnote{For the homological Thom
isomorphism, including the orientation local system, see
\cite[Appendix A.4]{CHO}. Here all the deleted submanifolds are
complex submanifolds, so their normal bundles are oriented.
The submanifolds need only be closed as subsets; compactness is
not required for this ordinary relative-homology calculation.}
\end{proof}

\begin{proposition}[Connected components]\label{prop:connectedness}
The full representation variety \(R\) is path connected. Its
singular locus has exactly \(2g\) connected components, and its
regular locus \(U\) has exactly \(g+1\) connected components.
All these components are path connected. In particular,
\[
H_0(R;\Z)\cong\Z,\qquad
H_0(\Sing R;\Z)\cong\Z^{2g},\qquad
H_0(U;\Z)\cong\Z^{g+1}.
\]
\end{proposition}

\begin{proof}
The abelian component \(R_0\cong A\) and each component
\(R_j\cong Q\times Q\), \(1\le j\le g\), are path connected.
By \eqref{eq:intersections}, every \(R_j\) meets \(R_0\).
Hence their union \(R\) is path connected.

The singular locus is the disjoint union of the two copies of
\(Q\) in each intersection \(R_0\cap R_j\). These \(2g\)
surfaces are path connected and closed in \(\Sing R\). Since
the union is finite and disjoint, each is also open in \(\Sing R\).
They are precisely its connected components. Thus connectedness
of \(R\) comes from the common abelian component \(R_0\);
the singular locus itself is disconnected.

For the regular locus, \eqref{eq:regular-decomposition} gives
\(g+1\) disjoint open-and-closed pieces. Each is the complement
of a closed submanifold of real codimension at least two in a
path-connected manifold. Lemma~\ref{lem:thom} gives
\(H_1(X,X\setminus D)=H_0(X,X\setminus D)=0\) in each case,
so the long exact sequence of the pair yields
\(H_0(X\setminus D)\cong H_0(X)\cong\Z\).
Each piece is therefore path connected. They are exactly the
\(g+1\) connected components of \(U\), and the three assertions
about zeroth homology follow.
\end{proof}

\section{Homology of the individual regular components}

\begin{proposition}\label{prop:abelian}
The abelian piece \(U_0\) has homology
\[
H_k(U_0)\cong
\begin{cases}
\Z, & k=0,\\
\Z^\mu, & k=1,\\
\Z^{\mu+1}, & k=3,\\
0, & \text{otherwise}.
\end{cases}
\]
\end{proposition}

\begin{proof}
Apply Lemma~\ref{lem:thom} to \(D\subset A\), with \(c=2\).
Since \(A\simeq S^3\) and \(D\simeq\bigsqcup^\mu S^2\),
the only nonzero relative groups are
\[
H_2(A,A\setminus D)\cong\Z^\mu,\qquad
H_4(A,A\setminus D)\cong\Z^\mu.
\]
The long exact sequence gives \(H_1(U_0)\cong\Z^\mu\),
\(H_2(U_0)=0\), and the short exact sequence
\[
0\longrightarrow\Z^\mu\longrightarrow H_3(U_0)
\longrightarrow\Z\longrightarrow0.
\]
This sequence splits because its quotient is free. It also gives
\(H_0(U_0)\cong\Z\) and \(H_k(U_0)=0\) for \(k>3\).
\end{proof}

\begin{lemma}\label{lem:intersection-map}
For \(X=Q\times Q\) and
\(D'=\Delta_+\sqcup\Delta_-\), the homomorphism
\[
\alpha:H_4(X)\longrightarrow H_4(X,X\setminus D')
\cong H_0(D')
\]
is, after choosing generators, the map
\[
\Z\longrightarrow\Z^2,\qquad 1\longmapsto(2,-2).
\]
In particular, \(\alpha\) is injective and
\(\operatorname{coker}\alpha\cong\Z\oplus\Z/2\Z\).
\end{lemma}

\begin{proof}
Use the complex orientations on \(Q\times Q\) and on the normal
bundles of the diagonal and antidiagonal.
The product \(L\times L\), where \(L\cong S^2\) is the compact
sphere in \eqref{eq:quadric-tangent}, represents a generator of
\(H_4(Q\times Q)\). The two coordinates of \(\alpha\) are its
intersection numbers with the diagonal and antidiagonal.

Under \eqref{eq:quadric-tangent}, the normal bundle of \(L\)
is isomorphic, as an unoriented real vector bundle, to \(TS^2\).
A small transverse normal perturbation \(L'\) is obtained from
the graph of a small multiple of the gradient of a height function
on \(S^2\). Its two zeros are nondegenerate and each has index
\(+1\). Thus the normal Euler number, and hence \(L\cdot L'\),
has absolute value \(2\). The intersection
\((L\times L')\cap\Delta_+\) computes this same number.

The automorphism \(\iota:Q\to Q\), \(\iota(V)=-V\), is holomorphic and
restricts on \(L\) to the antipodal map, which has degree \(-1\).
The automorphism \(\mathrm{id}\times\iota\) exchanges the diagonal
and antidiagonal and sends \([L\times L]\) to its negative.
Their intersection numbers therefore have opposite signs.
Choosing the domain generator gives the asserted vector. Its
entries have greatest common divisor \(2\), which gives the stated
kernel and cokernel.
\end{proof}

\begin{proposition}\label{prop:four-dimensional}
The common regular piece
\(W=(Q\times Q)\setminus(\Delta_+\cup\Delta_-)\) has homology
\[
H_k(W)\cong
\begin{cases}
\Z, & k=0,\\
\Z^2, & k=2,5,\\
\Z\oplus\Z/2\Z, & k=3,\\
0, & \text{otherwise}.
\end{cases}
\]
\end{proposition}

\begin{proof}
Apply Lemma~\ref{lem:thom} with \(X=Q\times Q\),
\(D'=\Delta_+\sqcup\Delta_-\), and \(c=4\). Since
\(X\simeq S^2\times S^2\) and \(D'\simeq S^2\sqcup S^2\),
the only nonzero relative groups are
\[
H_4(X,W)\cong\Z^2,\qquad H_6(X,W)\cong\Z^2.
\]
The sequence gives \(H_5(W)\cong\Z^2\) and
\[
0\longrightarrow H_4(W)\longrightarrow\Z
\xrightarrow{\alpha}\Z^2\longrightarrow H_3(W)
\longrightarrow0.
\]
Lemma~\ref{lem:intersection-map} gives \(H_4(W)=0\) and
\(H_3(W)\cong\Z\oplus\Z/2\Z\). In degrees at most two,
inclusion induces \(H_k(W)\cong H_k(X)\). All groups above
degree five vanish by the same sequence.
\end{proof}

\begin{proof}[Proof of Theorem~\ref{thm:regular}]
Combine \eqref{eq:regular-decomposition} with
Propositions~\ref{prop:abelian} and~\ref{prop:four-dimensional}.
Ordinary homology of this finite disjoint union is the direct sum
of the homology of its pieces. Proposition~\ref{prop:connectedness}
gives the component count. Since \(\mu=2g\), degree three is
\[
\Z^{\mu+1}\oplus
\bigl(\Z\oplus\Z/2\Z\bigr)^g
\cong\Z^{3g+1}\oplus(\Z/2\Z)^g.
\]
The other degrees follow immediately.
\end{proof}

\begin{corollary}[Nonaffineness]\label{cor:nonaffine}
Each four-dimensional regular component \(W_j\), \(1\le j\le g\),
is nonaffine. Consequently, the regular locus \(U\) is nonaffine.
\end{corollary}

\begin{proof}
The Andreotti--Frankel theorem states that a smooth affine complex
variety of dimension \(d\) has the homotopy type of a CW complex
of real dimension at most \(d\).\footnote{See
\cite[Theorem 2.2.1]{Achinger}.}
If \(W_j\) were affine, its complex dimension four would imply
\(H_5(W_j;\Z)=0\). This contradicts
Proposition~\ref{prop:four-dimensional}, which gives
\(H_5(W_j;\Z)\cong\Z^2\).
Since \(g\ge1\) and \(W_j=U\cap R_j\) is a closed subvariety
of \(U\), affineness of \(U\) would imply affineness of \(W_j\).
\end{proof}

\section{Fourth homology of the full variety}\label{sec:central}

The common-value map is
\[
\pi:R\longrightarrow A,\qquad \pi(X,Y)=X^p=Y^q.
\]
For integers \(r\ge1\) and \(\varepsilon\in\{1,-1\}\), put
\[
\Omega_r^\varepsilon=\{C\in A:C^r=\varepsilon I\},\qquad
S_\varepsilon=\pi^{-1}(\varepsilon I)
=\Omega_p^\varepsilon\times\Omega_q^\varepsilon.
\]
We write \(S_+=S_1\) and \(S_-=S_{-1}\).
The presentation has one generator in each block. The central-fiber
homology theorem therefore gives an inclusion-induced
isomorphism:\footnote{See \cite[Theorem 3]{LirianoCP}, with
\(m=n=1\).}
\begin{equation}\label{eq:central-theorem}
H_k(S_+)\oplus H_k(S_-)\xrightarrow{\ \cong\ }H_k(R)
\qquad(k>3).
\end{equation}

\begin{theorem}\label{thm:full-fourth}
Inclusion of the central fibers induces
\[
H_4(S_+;\Z)\oplus H_4(S_-;\Z)
\xrightarrow{\ \cong\ }H_4(R;\Z)\cong\Z^g.
\]
Moreover, \(H_k(R;\Z)=0\) for \(k>4\).
\end{theorem}

\begin{proof}
The polynomial \(t^r-\varepsilon\) has no repeated roots.
Every matrix in \(\Omega_r^\varepsilon\) is therefore
diagonalizable. Apart from the scalar matrices, its eigenvalues
form reciprocal pairs, each determining a conjugacy class
isomorphic to \(Q\). The numbers of such classes are
\[
N_r^+=\left\lfloor\frac{r-1}{2}\right\rfloor,
\qquad N_r^-=\left\lfloor\frac r2\right\rfloor.
\]
Consequently, \(S_\varepsilon\) is a disjoint union of points,
copies of \(Q\), and
\(g_\varepsilon=N_p^\varepsilon N_q^\varepsilon\) copies of
\(Q\times Q\). The K\"unneth theorem gives
\[
H_4(S_\varepsilon)\cong\Z^{g_\varepsilon},\qquad
H_k(S_\varepsilon)=0\quad(k>4).
\]
Since at least one of \(p,q\) is odd,
\[
g_++g_-=
\left\lfloor\frac{p-1}{2}\right\rfloor
\left\lfloor\frac{q-1}{2}\right\rfloor+
\left\lfloor\frac p2\right\rfloor
\left\lfloor\frac q2\right\rfloor
=\frac{(p-1)(q-1)}2=g.
\]
Apply \eqref{eq:central-theorem} in every degree \(k>3\).
\end{proof}

\begin{corollary}
The integral homology groups of \(U\) depend on \(p,q\) only
through \(g\), and
\[
\chi(U)=-4g,\qquad
g=\operatorname{rank}H_4(R)
=\operatorname{rank}H_0(U)-1.
\]
\end{corollary}

\begin{proof}
Use the two theorems and take the alternating sum of the free
ranks in Theorem~\ref{thm:regular}.
\end{proof}

For the trefoil, \(g=1\), so \(H_0(U)\cong\Z^2\),
\(H_1(U)\cong H_2(U)\cong H_5(U)\cong\Z^2\), and
\(H_3(U)\cong\Z^4\oplus\Z/2\Z\), while \(H_4(R)\cong\Z\).
For \(G_{5,3}\), the genus is four and the corresponding groups are
\[
\begin{gathered}
H_0(U)\cong\Z^5,\qquad
H_1(U)\cong H_2(U)\cong H_5(U)\cong\Z^8,\\
H_3(U)\cong\Z^{13}\oplus(\Z/2\Z)^4,
\qquad H_4(U)=0,\qquad H_4(R)\cong\Z^4.
\end{gathered}
\]

\paragraph*{Technological tools used}
OpenAI assisted with the typesetting of this document
and with reviewing all results and arguments for mathematical
accuracy and soundness. Gemini and Anthropic were used to double-check the
accuracy of the references and the clarity of the exposition.
The author takes full responsibility for the content of this
document.

\medskip
\begin{center}
\textsc{S.~Liriano} \\
Foro Cultural 81 \\
Centro Histórico \\
Guanajuato, México 36000 \\
\textit{Email:} \href{mailto:SAL21458@Yahoo.com}{SAL21458@Yahoo.com}
\end{center}

\end{document}